\documentclass[12pt,reqno]{amsart}
\usepackage{amsmath,amsfonts,amssymb,amsthm,amscd,amsbsy,mathtools}
\usepackage{fancyhdr}
\usepackage[dvipsnames,svgnames,x11names]{xcolor}
\usepackage{geometry}
\usepackage{graphicx}
\usepackage[pagebackref]{hyperref}
\usepackage{bookmark}
\usepackage{lineno}
\hypersetup{
  colorlinks=true,breaklinks=true,
  linkcolor=Fuchsia,citecolor=ForestGreen,urlcolor=NavyBlue,
  pdfauthor={Liang Huang and Yan Yu},
  pdftitle={Sharp discrete fractional integrals and improving estimates for cubic averages}
}
\theoremstyle{plain}
\newtheorem{theorem}{Theorem}[section]
\newtheorem{corollary}{Corollary}[section]
\newtheorem{lemma}{Lemma}[section]
\newtheorem{proposition}{Proposition}[section]
\numberwithin{equation}{section}
\allowdisplaybreaks
\newcommand{\Z}{\mathbb Z}
\newcommand{\T}{\mathbb T}
\newcommand{\R}{\mathbb R}
\newcommand{\eps}{\varepsilon}
\newcommand{\ind}{\mathbf 1}
\newcommand{\dd}{\,d}
\newcommand{\pair}[2]{\langle #1,#2\rangle}
\newcommand{\dy}{\mathcal D}
\newcommand{\E}{\ind_E}
\newcommand{\F}{\ind_F}
\newcommand{\dist}[1]{\left\|#1\right\|_{\T}}
\newcommand{\abs}[1]{\left|#1\right|}
\newcommand{\NN}{\mathbb N}

\definecolor{revisionblue}{RGB}{14,67,178}
\definecolor{revisionred}{RGB}{184,21,30}

\newif\ifshoworiginal
\showoriginaltrue

\begin{document}
\title[Discrete fractional integrals and cubic averages]
  {Sharp discrete fractional integrals and improving estimates for cubic averages}

\author{Liang Huang}
\author{Yan Yu}
\address{Liang Huang, Yan Yu:
  School of Science,
  Xi'an University of Posts and Telecommunications,
  Xi'an, Shaanxi 710121, China}
\email{lhuang@xupt.edu.cn, yanyu\_610@163.com}

\thanks{The first author was supported by the National Science Foundation of China (Grant No.~12501127).
The second author was supported by the Youth Innovation Team of Shaanxi Universities (Grant No.~25JP176).}
\date{}

\begin{abstract}
In this paper, we establish necessary and sufficient conditions for
strong, weak, and restricted weak type estimates for discrete fractional
integrals along the cubes. The strong type
result resolves the cubic case of a conjecture arising from the work
of Stein and Wainger. We also determine the optimal $\ell^p$-improving
bounds for discrete cubic averages, including the endpoint
$\ell^{5/3}\to\ell^{5/2}$. Both results follow from a single incidence
estimate obtained by combining a mixed mean value bound of Kawada and
Wooley with the Hardy--Littlewood circle method.

\medskip

\noindent\textbf{Key Words:} discrete fractional integrals, cubic averages,
$\ell^p$-improving estimates, Hardy--Littlewood circle method.

\noindent\textbf{Mathematics Subject Classification} 42B20, 42A45, 11P55.

\medskip
\end{abstract}

\maketitle

\section{Introduction}
The study of discrete analogues of various operators in harmonic analysis
has its classical roots in the work of M.~Riesz \cite{Riesz}, who
established the $L^p$ boundedness of the Hilbert transform and obtained
the $\ell^p$ boundedness of the discrete Hilbert transform as a byproduct.
Subsequently, boundedness results for a variety of other discrete maximal
and singular integral operators were deduced from those for their
continuous counterparts. Calder\'on and Zygmund \cite{CZ} observed that
the $L^p$ boundedness of a general class of singular integral operators
of convolution type implied the $\ell^p$ boundedness of their discrete
analogues. Bourgain \cite{Bourgain1,Bourgain2,Bourgain3} brought the
Hardy--Littlewood circle method into the study of discrete maximal
operators and pointwise ergodic theorems along arithmetic sequences. In this setting,
the circle method makes it possible to use estimates for exponential
sums to control the Fourier multipliers of discrete averages.

Stein and Wainger \cite{SW1} initiated the study of discrete fractional
integrals. For an integer $k\ge2$ and $0<\lambda<1$, define
\[
 I_{k,\lambda}f(n)=\sum_{m=1}^{\infty}\frac{f(n-m^k)}{m^\lambda}.
\]
Their approach applies the circle method to the Fourier multiplier. A weak-type
bound for this multiplier implies $\ell^p\rightarrow\ell^q$ estimates on the
scaling line for $1<p\le2\le q<\infty$. Stein and Wainger \cite{SW2} returned to the
quadratic problem using analytic interpolation. Oberlin \cite{O}
obtained further bounds by counting representations as differences of
squares. These results, together with Ionescu and Wainger's discrete
singular Radon transform estimates \cite{IW}, give the following sharp results.

\medskip
\noindent\textbf{Theorem A.}
Let $0<\lambda<1$ and $1\le p,q\le\infty$.
Then $I_{2,\lambda}:\ell^p(\Z)\to\ell^q(\Z)$ is bounded if and only if
\[
\begin{aligned}
\text{\rm(i)}\quad &\frac1q\le\frac1p-\frac{1-\lambda}{2},\\
\text{\rm(ii)}\quad &\frac1q<\lambda,\qquad \frac1p>1-\lambda.
\end{aligned}
\]

It is natural to consider the higher dimensions for $m$. Let $Q_1,Q_2$ be
positive definite quadratic forms in $d$ variables with integer
coefficients. Pierce considered the discrete fractional Radon transform
\[
 \mathcal R_\lambda f(n,t)=
 \sum_{m\in\Z^d\setminus\{0\}}
 \frac{f(n-m,t-Q_1(m))}{Q_2(m)^{d\lambda/2}},
 \qquad (n,t)\in\Z^d\times\Z.
\]

\medskip
\noindent\textbf{Theorem B} (\cite{Pierce1}).
Let $\lambda_d=0$ for $d=1,2$ and $\lambda_d=d/(2d+2)$ for $d\ge3$.
For $\lambda_d<\lambda<1$ and $1\le p,q\le\infty$,
$\mathcal R_\lambda:\ell^p(\Z^{d+1})\to\ell^q(\Z^{d+1})$
is bounded if and only if
\[
 \begin{aligned}
 \text{\rm(i)}\quad &\frac1q\le\frac1p-\frac{d}{d+2}(1-\lambda),\\
 \text{\rm(ii)}\quad &\frac1q<\lambda,\qquad \frac1p>1-\lambda.
 \end{aligned}
\]

On the other hand, one also considers $k\geq3$ for $I_{k,\lambda}$. The conjecture arising from Stein and Wainger's work \cite{SW1},
formulated explicitly by Pierce \cite{P} and discussed
by Kim \cite{Ki}, is that these tests suffice. More precisely,
for $k\ge3$ and $0<\lambda<1$, the map
$I_{k,\lambda}:\ell^p(\Z)\to\ell^q(\Z)$ is bounded if and only if
\begin{equation}\label{pierce}
 \frac1q\le\frac1p-\frac{1-\lambda}{k},
 \qquad \frac1p>1-\lambda,\qquad \frac1q<\lambda.
\end{equation}
For $k\ge3$, the multiplier approach encounters a difficulty
already visible in Waring's problem. Stein and Wainger \cite{SW1}
connected the integrability of $m_{k,\lambda}$ to Hypothesis $K^*$,
which concerns the mean square of the number of representations of
an integer as a sum of $k$ positive $k$th powers. Carro \cite{C}
and Pierce \cite{P} developed this connection further. Pierce obtained
partial results toward \eqref{pierce} using mean values of Weyl sums.
Kim \cite{Ki} derived operator bounds from counts of solutions of
alternating Diophantine equations.

Inspired the above results, we prove \eqref{pierce}
for $0<\lambda<1$ in this paper. We also determine which of
the strict inequalities can be relaxed for weak and restricted weak
type bounds. We state the result for the two-sided integral and
introduce the finite averages that enter its proof.

For $0<\lambda<1$, set
\begin{equation}\label{operator}
 J_\lambda f(n)=\sum_{m\in\Z\setminus\{0\}}
       \frac{f(n-m^3)}{|m|^\lambda},\qquad
 A_N f(n)=\frac1N\sum_{m=1}^N f(n-m^3).
\end{equation}
For $Rf(n)=f(-n)$, we have
\begin{equation}\label{reflect}
 J_\lambda=I_{3,\lambda}+RI_{3,\lambda}R,\qquad
 |I_{3,\lambda}f|\le J_\lambda|f|.
\end{equation}
We use counting measure on $\Z$ and take $\NN=\{1,2,\ldots\}$. We take $1\le p,q\le\infty$ and $1/r+1/r'=1$.
For $1\le q<\infty$ we write
\[
 \|g\|_{\ell^{q,\infty}}
 =\sup_{\alpha>0}\alpha\,\#\{n\in\Z:|g(n)|>\alpha\}^{1/q}.
\]
By \eqref{reflect}, each of the three bounds below holds for
$J_\lambda$ if and only if it holds for $I_{3,\lambda}$.
\begin{theorem}\label{frac}
\upshape
Let $0<\lambda<1$ and $1\le p,q\le\infty$. Then

(1) the operator $J_\lambda$ is of strong type $(p,q)$ if and only if
\begin{align}\label{main}
 &\frac1q\le\frac1p-\frac{1-\lambda}{3},\\
 &\frac1p>1-\lambda,\qquad \frac1q<\lambda.\notag
\end{align}

(2) the operator $J_\lambda$ is of weak type $(p,q)$ if and only if
\eqref{main} holds and
\[
 \frac1p>1-\lambda,\qquad \frac1q\le\lambda.
\]

(3) the operator $J_\lambda$ is of restricted weak type $(p,q)$ if and only if
\eqref{main} holds and
\[
 \frac1p\ge1-\lambda,\qquad \frac1q\le\lambda.
\]
\end{theorem}

For finite averages, Han, Kova\v{c}, Lacey, Madrid and Yang \cite{H} studied improving
estimates for discrete polynomial averages. For cubics, Glidewell's
general polynomial estimate \cite{G} gives
$\|A_N\|_{\ell^p\to\ell^{p'}}\lesssim_{\eps,p}
N^{-3(2/p-1)+\eps}$ for $11/6\le p\le2$.
Our second theorem reaches $p=5/3$ without the $N^\eps$ loss
and gives the optimal decay for all $p\le q$.

\begin{theorem}\label{finite}
For $N\in\NN$ and $1\le p\le q\le\infty$,
\begin{equation}\label{norm}
 \|A_N\|_{\ell^p\to\ell^q}\approx_{p,q}
 N^{-\min\{3(1/p-1/q),\,1/p,\,1/q'\}}.
\end{equation}
In particular, $\|A_N\|_{\ell^{5/3}\to\ell^{5/2}}\approx N^{-3/5}$.
\end{theorem}

The main difficulty in proving Theorem~\ref{frac} lies in
the endpoint estimates, which cannot be obtained directly
by summing the estimates for cubic averages over dyadic scales.
Thus, we first need the following mixed mean value estimate
of Kawada and Wooley \cite{KW}.

\medskip
\noindent\textbf{Theorem C} (\cite{KW}).
Let $M\in\NN$ and $U\subset\{1,\ldots,M^3\}$.
Then, for every $\eps>0$,
\[
 \int_0^1
 \left|\sum_{m=1}^M e^{2\pi i\alpha m^3}\right|^2
 \left|\sum_{u\in U} e^{2\pi i\alpha u}\right|^2
 \dd\alpha
 \lesssim_\eps M|U|+M^{1/2+\eps}|U|^{3/2}.
\]

\medskip
Combining Theorem~C with the Cauchy--Schwarz inequality,
we obtain a preliminary estimate with an $N^\eps$ loss.
To remove this loss, we employ the Hardy--Littlewood circle
method and exploit cancellation in the sum over reduced
numerators on the major arcs. This yields a refined
restricted type estimate, stated in Proposition~\ref{two},
which plays a central role in the proofs of both
Theorems~\ref{frac} and~\ref{finite}.

The paper is organized as follows. In Section~\ref{incsection}, we state the main incidence estimate
and derive a preliminary bound from a mixed mean value estimate of
Kawada and Wooley.
In Section~\ref{circle}, we apply the Hardy--Littlewood
circle method to remove the $N^\varepsilon$ loss and
complete the proof of Proposition~\ref{two}.
In Section~\ref{sum}, we prove Theorem~\ref{frac} by
establishing the sharp strong, weak and restricted weak
type estimates for discrete fractional integrals.
Finally, in Section~\ref{avsec}, we prove
Theorem~\ref{finite} by establishing the endpoint
$\ell^{5/3}\to\ell^{5/2}$ estimate.
\section{The incidence estimate}\label{incsection}
Write $\pair{f}{g}=\sum_n f(n)\overline{g(n)}$,
$e(s)=e^{2\pi i s}$, $\T=\R/\Z$ and $\dy=\{2^j:j=0,1,\ldots\}$.
For $f\in\ell^1(\Z)$ set $\widehat f(\alpha)=\sum_n f(n)e(-n\alpha)$.
Take $0\le w\in C_c^\infty((1/2,3))$ such that $w\ge1$ on $[1,2]$. For $N\in\NN$ set
\[
 S_N f(n)=\sum_{m\ge1}w(m/N) f(n-m^3).
\]
For nonempty finite sets $E,F\subset\Z$, set
\[
 a=\min(|E|,|F|),\quad b=\max(|E|,|F|),\quad P=|E||F|,
 \qquad L_N=\pair{S_N\E}{\F}.
\]
By the definition of $w,a$ and $P$, we have
\begin{equation}\label{triv}
 L_N=\sum_{m\ge1}w(m/N)|(E+m^3)\cap F|
 \lesssim \min(P,Na)\le\min(P,NP^{1/2}).
\end{equation}
We use the next proposition to prove both main theorems.
\begin{proposition}\label{two}
For $s>0$ define
\[
 \rho(s)=\min(s,s^{-1})^{1/90},\qquad
 W_N(P)=\rho(P/N)+\rho(P/N^6).
\]
Then
\begin{equation}\label{twoscale}
 L_N\lesssim N^{2/5}P^{3/5} W_N(P),
\end{equation}
uniformly in $N,E,F$.
\end{proposition}

\subsection{The mixed mean value}
For $M\in\NN$ and $U\subset\{1,\ldots,M^3\}$,
Plancherel's identity gives the following equivalent form of
Theorem~C for each $\eps>0$ (see also Davenport \cite{D}).
\begin{equation}\label{moment}
 \sum_{n\in\Z}\left|\sum_{m=1}^{M}\ind_U(n-m^3)\right|^2
 \lesssim_\eps M|U|+M^{1/2+\eps}|U|^{3/2}.
\end{equation}
We now extend \eqref{moment} to every finite set $U\subset\Z$.
For such a set, decompose
\[
 U=\bigcup_{h\in\Z} U_h,\qquad
 U_h=U\cap(hM^3,(h+1)M^3].
\]
Since $U_h-hM^3\subset\{1,\ldots,M^3\}$, using \eqref{moment}, we have
\begin{align*}
 \sum_n\left|\sum_{m=1}^M\ind_{U_h}(n-m^3)\right|^2
 &=\sum_n\left|\sum_{m=1}^M\ind_{U_h-hM^3}(n-m^3)\right|^2\\
 &\lesssim_\eps M|U_h|+M^{1/2+\eps}|U_h|^{3/2},
\end{align*}
with a constant independent of $h$. For $1\le m\le M$,
\[
 n-m^3\in U_h\ \Longrightarrow\
 hM^3<n\le(h+2)M^3\ \Longrightarrow\
 n/M^3-2\le h<n/M^3 .
\]
Hence
\begin{align*}
 \sum_n\left|\sum_{m=1}^M\ind_U(n-m^3)\right|^2
 &\le 2\sum_h\sum_n\left|\sum_{m=1}^M\ind_{U_h}(n-m^3)\right|^2\\
 &\lesssim_\eps\sum_h\big(M|U_h|+M^{1/2+\eps}|U_h|^{3/2}\big)\\
 &\le M|U|+M^{1/2+\eps}|U|^{3/2},
\end{align*}
since $\sum_h|U_h|=|U|$ and $\sum_h|U_h|^{3/2}\le |U|^{3/2}$.

The map $(u,v)\mapsto(-v,-u)$ preserves $v-u$, so
$L_N(E,F)=L_N(-F,-E)$. We may assume
$|E|=a\le b=|F|$. Note
\[
 0\le S_N\E(n)\le\|w\|_\infty\sum_{m=1}^{3N}\E(n-m^3).
\]
By the Cauchy--Schwarz inequality and \eqref{moment} with $M=3N$ and $2\eps$ in place of $\eps$, we obtain
\begin{align*}
 L_N^2&\le |F|\sum_{n\in F}|S_N\E(n)|^2
 \le b\|S_N\E\|_2^2\\
 &\lesssim_{\eps,w} b\big(Na+N^{1/2+2\eps}a^{3/2}\big)\\
 &= NP+N^{1/2+2\eps}P a^{1/2}.
\end{align*}
Using $a\le P^{1/2}$, we obtain
\begin{align}
 L_N&\lesssim_{\eps,w} N^{1/2}P^{1/2}
      +N^{1/4+\eps}P^{1/2}a^{1/4}\notag\\
 &\le N^{1/2}P^{1/2}+N^{1/4+\eps}P^{5/8}.\label{energy}
\end{align}
Dividing \eqref{energy} by $N^{2/5}P^{3/5}$ yields
\begin{equation}\label{ratio}
 \frac{L_N}{N^{2/5}P^{3/5}}\lesssim_\eps
 (N/P)^{1/10}+N^\eps(P/N^6)^{1/40}.
\end{equation}
For fixed
$\delta>0$, taking $\eps=\delta/80$, we have
\[
 N^\eps(P/N^6)^{1/40}
 \le N^{-\delta/80} \quad\text{for }\; P\le N^{6-\delta}.
\]
At $P=N^6$, however, the second term is $N^\eps$. We use the
circle method to remove this loss.
\section{The circle method and removal of the loss}\label{circle}
\begin{proposition}\label{fourierprop}
For $L_N$ as in \eqref{triv}, we have
\begin{equation}\label{analytic}
 L_N\lesssim N^{1/3}P^{11/18}+N^{99/100}P^{1/2}.
\end{equation}
\end{proposition}
By the orthogonality identity
$\int_{\T}e(j\alpha)\dd\alpha=\ind_{\{0\}}(j)$ for $j\in\Z$,
\begin{equation}\label{fourier}
L_N=\int_\T m_N\widehat{\E}\,\overline{\widehat{\F}}\dd\alpha,
 \qquad m_N(\alpha)=\sum_m w(m/N)e(-m^3\alpha).
\end{equation}
For a bounded multiplier $M$ on $\T$, define
$K(l)=\int_{\T}M(\alpha)e(l\alpha)\dd\alpha$ for $l\in\Z$. It is straight to check that
\begin{equation}\label{pairbounds}
 \abs{\int_\T M\widehat{\E}\,\overline{\widehat{\F}}\dd\alpha}
 \le\min\{\|M\|_\infty P^{1/2},\,\|K\|_\infty P\}.
\end{equation}
\subsection{Summation over reduced numerators}
For $r\ge1$ and $c,l\in\Z$, let
\[
 G(c,r)=\frac1r\sum_{v\bmod r}e(-cv^3/r),\qquad
 R_r(l)=\#\{v\bmod r:v^3\equiv l\pmod r\}.
\]
Set $G(c,1)=R_1(l)=1$. For $(c,r)=1$, by the complete sum estimate \cite{V} with degree $3$, we have
\begin{equation}\label{g}
 |G(c,r)|
 =\frac1r\left|\sum_{v\bmod r}e(-cv^3/r)\right|
 \lesssim \frac{r^{1-1/3}}r
 =r^{-1/3}.
\end{equation}
The kernel estimate will require cancellation in the sum over $c$.

\begin{lemma}\label{complete}
Let
\[
 C_r(l)=\sum_{c\bmod r}^{*}G(c,r)e(cl/r),
\]
where the star denotes
summation over reduced residue classes, including $0\bmod 1$.
Then, for every $\eps>0$ and $X\ge1$,
\begin{equation}\label{ram}
 \sup_{l\in\Z}\sum_{r\le X}|C_r(l)|
 \lesssim_\eps X^{1+\eps}.
\end{equation}
\end{lemma}

\begin{proof}
By the orthogonality relation
\[
 \frac1r\sum_{c\bmod r}e(cn/r)
 =
 \begin{cases}
  1,&r\mid n,\\
  0,&r\nmid n,
 \end{cases}
\]
we have
\begin{align*}
 R_r(l)
 &=\sum_{v\bmod r}\ind_{\{v^3\equiv l\pmod r\}}=\frac1r\sum_{v\bmod r}\sum_{c\bmod r}
           e\left(\frac{c(l-v^3)}r\right)\\
 &=\sum_{c\bmod r}G(c,r)e(cl/r).
\end{align*}

For each $d\mid r$, writing $c=(r/d)b$ with $(b,d)=1$, we obtain
\begin{align*}
 G\left(\frac rd b,r\right)
 &=\frac1r\sum_{v\bmod r}e(-bv^3/d)=\frac1r\sum_{u=0}^{d-1}
       \sum_{j=0}^{r/d-1}e\left(-\frac{b(u+jd)^3}{d}\right)\\
 &=\frac1d\sum_{u\bmod d}e(-bu^3/d)=G(b,d).
\end{align*}
Grouping $c\bmod r$ by $d=r/\gcd(c,r)$, including $d=1$ for $c=0$, gives
\begin{equation}\label{rootidentity}
 R_r(l)=\sum_{d\mid r}\sum_{b\bmod d}^{*}G(b,d)e(bl/d)
       =\sum_{d\mid r}C_d(l).
\end{equation}
By M\"obius inversion \cite[Section 2.7]{Ap},
\[
 C_r(l)=\sum_{d\mid r}\mu(r/d)R_d(l).
\]
Writing $R(d)=\max_{l\bmod d}R_d(l)$, we obtain
\begin{align}
 \sum_{r\le X}|C_r(l)|
 &\le\sum_{r\le X}\sum_{d\mid r}R(d)
 =\sum_{d\le X}\left\lfloor\frac Xd\right\rfloor R(d)\notag\\
 &\le X^{1+\eps}\sum_{d=1}^{\infty}\frac{R(d)}{d^{1+\eps}}.
 \label{mob}
\end{align}
It remains to show that
\begin{equation}\label{rootseries}
 \sum_{d=1}^{\infty}\frac{R(d)}{d^{1+\eps}}
 <\infty
 \qquad(\eps>0).
\end{equation}
For $(r,s)=1$, the Chinese remainder theorem \cite{Ap}
gives $R_{rs}(l)=R_r(l)R_s(l)$. It also allows the maximizing
residues to be chosen independently, so
\[
 R(rs)=\max_{l\bmod rs}R_r(l)R_s(l)
      =\max_{u\bmod r}R_r(u)\max_{v\bmod s}R_s(v)=R(r)R(s).
\]

We claim that, for every prime $\ell$ and $k\ge1$,
\begin{equation}\label{primeroot}
 R(\ell^k)\le 3\ell^{\lfloor2k/3\rfloor}.
\end{equation}
If $\ell^k\mid l$, then
$v^3\equiv l\pmod{\ell^k}$ if and only if $\ell^{\lceil k/3\rceil}\mid v$.
Thus
\begin{equation}\label{zeroroot}
 R_{\ell^k}(l)=\ell^{k-\lceil k/3\rceil}=\ell^{\lfloor 2k/3\rfloor}.
\end{equation}
If $\ell^k\nmid l$, every solution satisfies
\[
 3v_\ell(v)=v_\ell(v^3)=v_\ell(l).
\]
In particular, if
$3\nmid v_\ell(l)$, then $R_{\ell^k}(l)=0$.
Suppose that $v_\ell(l)=3j<k$. Set
$v=\ell^ju$ and $l=\ell^{3j}l_0$.
Then $\ell\nmid u l_0$ and
\[
 v^3\equiv l\pmod{\ell^k}
 \quad\Longleftrightarrow\quad u^3\equiv l_0\pmod{\ell^{k-3j}}.
\]
Let $h\ge1$. If $\ell\ne3$, then $3u^2\not\equiv0\pmod\ell$
at every root modulo $\ell$. The simple-root lifting theorem and
the root bound over a field \cite[Chapter 5]{Ap} give
\begin{align*}
 \#\{u\bmod\ell^h:u^3\equiv l_0\pmod{\ell^h}\}
 &=\#\{u\bmod\ell:u^3\equiv l_0\pmod\ell\}\le3.
\end{align*}

If $\ell=3$, assume that a solution $u_0$ exists. Since
$(u_0,3)=1$, multiplication by $u_0^{-1}$ gives a bijection
\[
 \{u\bmod3^h:u^3\equiv l_0\pmod{3^h}\}
 \longrightarrow
 \{v\bmod3^h:v^3\equiv1\pmod{3^h}\}.
\]
If $v^3\equiv1\pmod{3^h}$, then $v\equiv1\pmod3$. Hence
\[
 v^2+v+1=(v-1)^2+3(v-1)+3\equiv3\pmod9 .
\]
Since $3^h\mid(v-1)(v^2+v+1)$ and $v_3(v^2+v+1)=1$,
we have $3^{h-1}\mid v-1$. Consequently,
\begin{align*}
 \#\{u\bmod3^h:u^3\equiv l_0\pmod{3^h}\}
 &=\#\{v\bmod3^h:v^3\equiv1\pmod{3^h}\}\\
 &\le\#\{v\bmod3^h:v\equiv1\pmod{3^{h-1}}\}\\
 &=3.
\end{align*}
Thus, in both cases,
\begin{equation}\label{unitroot}
 \#\{u\bmod\ell^h:u^3\equiv l_0\pmod{\ell^h}\}
 \le3,
 \qquad h\ge1,\quad (\ell,l_0)=1.
\end{equation}
Each solution modulo $\ell^{k-3j}$ has exactly
$\ell^{(k-j)-(k-3j)}=\ell^{2j}$ representatives modulo $\ell^{k-j}$,
the modulus for $u$ in $v=\ell^ju\bmod\ell^k$. Thus \eqref{unitroot} gives
\begin{align}
 R_{\ell^k}(l)
 &=\ell^{2j}
   \#\left\{u\bmod\ell^{k-3j}:
          u^3\equiv l_0\pmod{\ell^{k-3j}}\right\}\notag\\
 &\le3\ell^{\lfloor2k/3\rfloor},
 \label{nonzeroroot}
\end{align}
where the last inequality follows from $3j<k$. This proves \eqref{primeroot}.

Grouping $k$ in triples gives
\[
 3\sum_{k\ge1}\ell^{-\lceil k/3\rceil-k\eps}
 =3\ell^{-1-\eps}\frac{1+\ell^{-\eps}+\ell^{-2\eps}}
                       {1-\ell^{-1-3\eps}}
 \le18\ell^{-1-\eps}.
\]
By the Euler product formula \cite{Ap} and $1+x\le e^x$, we obtain
\begin{align*}
 \sum_{d=1}^{\infty}\frac{R(d)}{d^{1+\eps}}
 &=\prod_{\ell\ {\rm prime}}
   \left(1+\sum_{k=1}^{\infty}
       \frac{R(\ell^k)}{\ell^{k(1+\eps)}}\right)\leq\prod_{\ell\ {\rm prime}}\left(1+
       3\sum_{k\ge1}\ell^{-\lceil k/3\rceil-k\eps}\right)\\
 &\le\prod_{\ell\ {\rm prime}}
        \big(1+18\ell^{-1-\eps}\big)\le\exp\left(18\sum_{\ell\ {\rm prime}}
                       \ell^{-1-\eps}\right)\\
 &\le\exp\left(18\sum_{n=2}^{\infty}n^{-1-\eps}\right)<\infty.
\end{align*}
The Euler product identity follows initially for finite sets
of primes and then by monotone convergence.

Finally, substituting \eqref{rootseries} into \eqref{mob},
we conclude that
\begin{align*}
 \sup_{l\in\Z}\sum_{r\le X}
 \left|\sum_{c\bmod r}^{*}G(c,r)e(cl/r)\right|
 &\le X^{1+\eps}
       \sum_{d=1}^{\infty}\frac{R(d)}{d^{1+\eps}}\lesssim_\eps X^{1+\eps}.
\end{align*}
This completes the proof.
\end{proof}
\subsection{Rational approximation}

In view of \eqref{triv}, we may assume that $N$ is sufficiently
large. Set $H=\lfloor N^{1/10}\rfloor$ and
\[
  V(s)=\int_{\R}w(u)e(-su^3)\dd u.
\]
Since $u$ stays away from zero on $\operatorname{supp}w$,
two integrations by parts using
$\frac{d}{du}e(-su^3)=-6\pi i s u^2 e(-su^3)$ for $|s|\ge1$,
together with $|V(s)|\le\|w\|_1$, give
\[
 |V(s)|\lesssim_w(1+|s|)^{-2}.
\]
For $1\le r\le H$, $0\le c<r$ and $(c,r)=1$, define
\[
 \mathfrak M(c,r)
 =\left\{\alpha\in\T:
    \dist{\alpha-\frac cr}\le\frac{2H}{N^3}\right\},
\]
where
\[
 \dist{\alpha}=\min_{n\in\Z}|\alpha-n|.
\]
Let
\[
 \mathfrak M
 =\bigcup_{1\le r\le H}
   \bigcup_{c\bmod r}^{*}\mathfrak M(c,r).
\]
Distinct reduced fractions with denominators at most $H$
are separated on $\T$ by at least $H^{-2}>4H/N^3$.
Thus the arcs are disjoint.

We claim that, uniformly for
$\alpha=c/r+\beta\in\mathfrak M(c,r)$,
\begin{equation}\label{approx}
 m_N\left(\frac cr+\beta\right)
 =NG(c,r)V(N^3\beta)+O_w(H^2),
 \qquad |\beta|\le\frac{2H}{N^3}.
\end{equation}
Taking $\beta$ to be the signed representative nearest zero and
splitting the sum into residue classes, we obtain
\begin{align}
 m_N\left(\frac cr+\beta\right)
 &=\sum_{v\bmod r}
   \sum_{\substack{m\in\Z\\m\equiv v\pmod r}}
      w(m/N)e\left(-\frac{cm^3}{r}\right)
      e(-\beta m^3)\notag\\
 &=\sum_{v\bmod r}e\left(-\frac{cv^3}{r}\right)
   \sum_{\substack{m\in\Z\\m\equiv v\pmod r}}
w(m/N)e(-\beta m^3).
 \label{residue}
\end{align}

The error in Euler's summation formula \cite{Ap}
on a progression of step $r$ is bounded uniformly in $v,r$ by
\[
 \int_{\R}\left|\frac{d}{du}\big(w(u)e(-N^3\beta u^3)\big)\right|\dd u
 \le \|w'\|_1+6\pi N^3|\beta|\int_{\R}u^2|w(u)|\dd u.
\]
The integral term is $N V(N^3\beta)/r$. Hence
\begin{equation}\label{residueapprox}
 \sum_{\substack{m\in\Z\\m\equiv v\pmod r}}
      w(m/N)e(-\beta m^3)
 =\frac Nr V(N^3\beta)
    +O_w(1+N^3|\beta|),
\end{equation}
uniformly in $v$ and $r$. Substituting \eqref{residueapprox} into \eqref{residue}, we obtain
\begin{align*}
 m_N\left(\frac cr+\beta\right)
 &=\frac Nr V(N^3\beta)
    \sum_{v\bmod r}e\left(-\frac{cv^3}{r}\right)
    +O_w\big(r(1+N^3|\beta|)\big)\\
 &=NG(c,r)V(N^3\beta)+O_w(H^2),
\end{align*}
where we use $r\le H$ and $|\beta|\le\frac{2H}{N^3}$.

Let $\mathfrak m=\T\setminus\mathfrak M$. For a real representative
of $\alpha\in\mathfrak m$, Dirichlet's approximation theorem
\cite[Lemma 2.1]{V} with parameter $\lfloor N^3/H\rfloor$ gives
a reduced fraction $c/r$ with
\[
 H< r\le N^3/H,\qquad
 |\alpha-c/r|\le\min\{r^{-2},2H/(rN^3)\}.
\]
Indeed, if $r\le H$, then
\[
 \dist{\alpha-\frac cr}
 \le\left|\alpha-\frac cr\right|
 \le\frac{2H}{rN^3}
 \le\frac{2H}{N^3},
\]
which implies
\[
 \alpha\in\mathfrak M(c,r)\subset\mathfrak M.
\]
This is impossible.

For $1\le M\le3N$, Weyl's inequality \cite{V} gives
\begin{align*}
 \left|\sum_{m=1}^{M}e(-m^3\alpha)\right|
 &\lesssim_\eps
 M^{1+\eps}
 \left(\frac1r+\frac1M+\frac r{M^3}\right)^{1/4}\\
 &\lesssim_\eps N^{1+\eps}
   \left(\frac1r+\frac1N+\frac r{N^3}\right)^{1/4}.
\end{align*}
The second inequality follows from
$M^4/r+M^3+Mr\le81(N^4/r+N^3+Nr)$.
Since $H<r\le N^3/H$ and $H\le N$, we obtain
\begin{align}
 \max_{1\le M\le3N}
 \left|\sum_{m=1}^{M}e(-m^3\alpha)\right|
 &\lesssim_\eps
 N^{1+\eps}
 \left(\frac1r+\frac1N+\frac r{N^3}\right)^{1/4}
 \notag\\
 &\lesssim_\eps N^{1+\eps}H^{-1/4}.
 \label{weylminor}
\end{align}
Since $\operatorname{supp}w\subset(1/2,3)$, partial summation gives
\begin{align*}
 m_N(\alpha)
 &=\sum_{m=1}^{3N}w(m/N)e(-m^3\alpha)\\
 &=\sum_{m=1}^{3N-1}
   \left[
      w\left(\frac mN\right)
      -w\left(\frac{m+1}{N}\right)
   \right]
   \sum_{j=1}^{m}e(-j^3\alpha).
\end{align*}
Combining this with \eqref{weylminor}, we obtain
\begin{align*}
 |m_N(\alpha)|
 &\le\|w'\|_{L^1(\R)}
    \max_{1\le M\le3N}
    \left|\sum_{m=1}^{M}e(-m^3\alpha)\right|\\
 &\lesssim_{\eps,w}N^{1+\eps}H^{-1/4}\\
 &\lesssim_{\eps,w}N^{1+\eps-1/40},
\end{align*}
where we have used
\[
 H=\lfloor N^{1/10}\rfloor\ge\tfrac12N^{1/10}.
\]
Taking $\eps=1/200$, we conclude that
\begin{equation}\label{minorbound}
 \sup_{\alpha\in\mathfrak m}|m_N(\alpha)|
 \lesssim_w
 N^{1+\frac1{200}-\frac1{40}}
 =N^{1-\frac1{50}}
 =N^{49/50}.
\end{equation}

Finally, combining \eqref{approx} and \eqref{minorbound} with
the disjointness of the major arcs yields
\begin{align}
 m_N(\alpha)
 &=N\sum_{1\le r\le H}\sum_{c\bmod r}^{*}
      G(c,r)
      V\left(N^3\left(\alpha-\frac cr\right)\right)
      \ind_{\mathfrak M(c,r)}(\alpha)
      +\mathcal E_N(\alpha),
 \label{majorminordecomposition}
\end{align}
where $\alpha-c/r$ is represented in $[-1/2,1/2)$ and
\begin{align*}
 \|\mathcal E_N\|_{L^\infty(\T)}
 \lesssim_w
   \max\left\{H^2,N^{49/50}\right\}
 \le C_wN^{99/100}.
\end{align*}
\subsection{Proof of Proposition~\ref{fourierprop}}
For each $Q\in\dy$ with $Q\le H$, set
\begin{equation}\label{MQ}
 M_Q(\alpha)
 =N\sum_{\substack{Q\le r<2Q\\r\le H}}
   \sum_{c\bmod r}^{*}
   G(c,r)V\left(N^3\left(\alpha-\frac cr\right)\right)
   \ind_{\mathfrak M(c,r)}(\alpha),
\end{equation}
where $\alpha-c/r$ is identified with its representative
in $[-1/2,1/2)$.

Grouping the denominators in \eqref{majorminordecomposition} gives
\[
 m_N(\alpha)
 =\sum_{\substack{Q\in\dy\\Q\le H}}M_Q(\alpha)
   +\mathcal E_N(\alpha).
\]
By the disjointness of the major arcs,
\[
 \sum_{1\le r\le H}\sum_{c\bmod r}^{*}
       \ind_{\mathfrak M(c,r)}(\alpha)
 =\ind_{\mathfrak M}(\alpha).
\]
Consequently, for $\alpha\in\mathfrak M(c,r)$,
\begin{align*}
 \sum_{\substack{Q\in\dy\\Q\le H}}M_Q(\alpha)
 &=N\sum_{1\le r'\le H}\sum_{c'\bmod r'}^{*}
    G(c',r')
    V\left(N^3\left(\alpha-\frac{c'}{r'}\right)\right)
    \ind_{\mathfrak M(c',r')}(\alpha)\\
 &=NG(c,r)
    V\left(N^3\left(\alpha-\frac cr\right)\right).
\end{align*}
It follows from \eqref{approx} that
\begin{align*}
 \sup_{\alpha\in\mathfrak M}|\mathcal E_N(\alpha)|
 &=\sup_{\substack{1\le r\le H\\(c,r)=1}}
   \sup_{|\beta|\le 2H/N^3}
   \left|m_N\left(\frac cr+\beta\right)
       -NG(c,r)V(N^3\beta)\right|\\
 &\lesssim_w H^2\lesssim N^{1/5}.
\end{align*}
On the other hand, for $\alpha\in\mathfrak m$,
\[
 M_Q(\alpha)=0
 \qquad\text{for every }Q\in\dy,\quad Q\le H.
\]
Hence, by \eqref{minorbound},
\[
 \sup_{\alpha\in\mathfrak m}|\mathcal E_N(\alpha)|
 =\sup_{\alpha\in\mathfrak m}|m_N(\alpha)|
 \lesssim_w N^{49/50}.
\]
Combining these estimates, we obtain
\begin{align*}
 \|\mathcal E_N\|_{L^\infty(\T)}
 \lesssim_w N^{99/100}.
\end{align*}
By \eqref{g}, the decay of $V$ and disjointness of the arcs,
\begin{align*}
 |M_Q(\alpha)|
 &\le N\sum_{\substack{Q\le r<2Q\\r\le H}}
       \sum_{c\bmod r}^{*}
       |G(c,r)|
       \left|V\left(N^3\left(\alpha-\frac cr\right)\right)\right|
       \ind_{\mathfrak M(c,r)}(\alpha)\\
 &\lesssim_w N
       \sum_{\substack{Q\le r<2Q\\r\le H}}
       \sum_{c\bmod r}^{*}
       \frac{r^{-1/3}
       \ind_{\mathfrak M(c,r)}(\alpha)}
       {(1+N^3\dist{\alpha-c/r})^2}\\
 &\lesssim_w NQ^{-1/3}
       \sum_{\substack{Q\le r<2Q\\r\le H}}
       \sum_{c\bmod r}^{*}
       \ind_{\mathfrak M(c,r)}(\alpha)\\
 &\le C_wNQ^{-1/3}.
\end{align*}
Therefore,
\begin{equation}\label{MQinfty}
 \|M_Q\|_{L^\infty(\T)}
 \lesssim_w NQ^{-1/3}.
\end{equation}

By Cauchy--Schwarz inequality and Plancherel's identity, we have
\begin{align}
 \left|\int_{\T}M_Q(\alpha)
       \widehat{\E}(\alpha)
       \overline{\widehat{\F}(\alpha)}\dd\alpha\right|
 &\quad\le \|M_Q\|_{L^\infty(\T)}
       \|\widehat{\E}\|_{L^2(\T)}
       \|\widehat{\F}\|_{L^2(\T)}\notag\\
 &\quad\lesssim NQ^{-1/3}P^{1/2}.
 \label{MQl2}
\end{align}
Let
\[
 K_Q(l)=\int_{\T}M_Q(\alpha)e(l\alpha)\dd\alpha,
 \qquad l\in\Z.
\]
By \eqref{MQ} and the definition of $\mathfrak M(c,r)$,
\begin{align*}
 K_Q(l)
 =N\sum_{\substack{Q\le r<2Q\\r\le H}}
     \sum_{c\bmod r}^{*}G(c,r)
   \int_{\mathfrak M(c,r)}
        V\left(N^3\left(\alpha-\frac cr\right)\right)
        e(l\alpha)\dd\alpha.
\end{align*}
Substituting $\beta=\alpha-c/r$ and $s=N^3\beta$ gives
\begin{align*}
 \int_{\mathfrak M(c,r)}
       V\left(N^3\left(\alpha-\frac cr\right)\right)
       e(l\alpha)\dd\alpha
 &=
   \int_{-2H/N^3}^{2H/N^3}
       V(N^3\beta)
       e\left(l\left(\frac cr+\beta\right)\right)\dd\beta\\
 &=
   \frac1{N^3}e\left(\frac{cl}{r}\right)
   \int_{-2H}^{2H}V(s)e\left(\frac{ls}{N^3}\right)\dd s.
\end{align*}
The above identity also holds for the arc containing zero, since
\[
 e(l(\alpha+1))=e(l\alpha),\qquad l\in\Z.
\]

Consequently,
\begin{align}
 K_Q(l)
 &=\frac1{N^2}
   \left(\int_{-2H}^{2H}
      V(s)e\left(\frac{ls}{N^3}\right)\dd s\right)
   \sum_{\substack{Q\le r<2Q\\r\le H}}
   \sum_{c\bmod r}^{*}
      G(c,r)e\left(\frac{cl}{r}\right)\notag\\
 &=\frac1{N^2}
   \left(\int_{-2H}^{2H}
      V(s)e\left(\frac{ls}{N^3}\right)\dd s\right)
   \sum_{\substack{Q\le r<2Q\\r\le H}}C_r(l).
 \label{kernelidentity}
\end{align}

Combining Lemma~\ref{complete} and the estimates for $V$, we conclude that
\begin{equation}\label{KQinfty}
 \|K_Q\|_{\ell^\infty(\Z)}
 \lesssim_\eps N^{-2}Q^{1+\eps}.
\end{equation}
It is straight to check that
\begin{align}
 \left|\int_{\T}M_Q(\alpha)
      \widehat{\E}(\alpha)
      \overline{\widehat{\F}(\alpha)}\dd\alpha\right|
 &\le\sum_{u\in E}\sum_{v\in F}|K_Q(v-u)|
      \notag\\
 &\lesssim_\eps N^{-2}Q^{1+\eps}P,
 \label{MQl1}
\end{align}
where we use \eqref{KQinfty} in the last inequality.

By \eqref{MQl2} and \eqref{MQl1},
\begin{equation}\label{MQminimum}
 \left|\int_\T M_Q\widehat{\E}\,\overline{\widehat{\F}}\dd\alpha\right|
 \lesssim_\eps
 \min\{N^{-2}Q^{1+\eps}P,\,NQ^{-1/3}P^{1/2}\}.
\end{equation}
For $0<\theta<1$, bounding the minimum by the weighted geometric mean gives
\begin{align}
 &\left|\int_{\T}M_Q
       \widehat{\E}\,\overline{\widehat{\F}}\dd\alpha\right|
       \notag\\
 &\quad\lesssim_\eps
      (N^{-2}Q^{1+\eps}P)^\theta
      (NQ^{-1/3}P^{1/2})^{1-\theta}\notag\\
 &\quad=
      N^{-2\theta+1-\theta}
      P^{\theta+(1-\theta)/2}
      Q^{(1+\eps)\theta-(1-\theta)/3}\notag\\
 &\quad=
      N^{1-3\theta}
      P^{(1+\theta)/2}
Q^{(4\theta-1)/3+\eps\theta}.
 \label{generalinterpolation}
\end{align}
Summability over dyadic $Q$ requires
$(4\theta-1)/3+\eps\theta<0$. Moreover,
\[
 \frac{N^{1-3\theta}P^{(1+\theta)/2}}{N^{2/5}P^{3/5}}
 =\left(\frac{P}{N^6}\right)^{(\theta-1/5)/2}.
\]
To gain decay for $P<N^6$, we need $\theta>1/5$.
We therefore choose $0<\eps<1/3$ and
\[
 \frac15<\theta<\frac1{4+3\eps}.
\]
For example, take
\[
 \theta=\frac29,\qquad
 \eps=\frac1{12}.
\]
Consequently,
\begin{align}
 \left|\int_{\T}
       \left(\sum_{\substack{Q\in\dy\\Q\le H}}M_Q(\alpha)\right)
       \widehat{\E}(\alpha)
       \overline{\widehat{\F}(\alpha)}\dd\alpha\right|
 &\quad\lesssim
   N^{1/3}P^{11/18}
   \sum_{\substack{Q\in\dy\\Q\le H}}Q^{-1/54}
   \notag\\
 &\quad\lesssim N^{1/3}P^{11/18}.
 \label{majorcontribution}
\end{align}

For the error term, apply \eqref{pairbounds} with
$\|\mathcal E_N\|_\infty\lesssim_w N^{49/50}\le N^{99/100}$. Thus
\begin{equation}\label{errorcontribution}
 \left|\int_\T\mathcal E_N\widehat{\E}\,
                  \overline{\widehat{\F}}\dd\alpha\right|
 \lesssim_w N^{99/100}P^{1/2}.
\end{equation}
Combining \eqref{fourier}, \eqref{majorcontribution} and
\eqref{errorcontribution} yields
\[
 L_N\le\left|\int_\T\left(\sum_{Q\le H,\ Q\in\dy}M_Q\right)
           \widehat{\E}\,\overline{\widehat{\F}}\dd\alpha\right|
   +\left|\int_\T\mathcal E_N\widehat{\E}\,
          \overline{\widehat{\F}}\dd\alpha\right|
 \lesssim N^{1/3}P^{11/18}+N^{99/100}P^{1/2}.
\]
This proves Proposition~\ref{fourierprop}.
\hfill$\square$
\subsection{Proof of Proposition~\ref{two}}\label{combine}
Taking the smaller of \eqref{energy} and \eqref{analytic} gives
\begin{align}
 L_N&\lesssim_\eps (NP)^{1/2}+N^{1/3}P^{11/18}+\min\{N^{1/4+\eps}P^{5/8},N^{99/100}P^{1/2}\}.
 \label{minimumcombine}
\end{align}
Since $\frac89\cdot\frac58+\frac19\cdot\frac12=\frac{11}{18}$,
\begin{align*}
 \min\{N^{1/4+\eps}P^{5/8},N^{99/100}P^{1/2}\}
 &\le (N^{1/4+\eps}P^{5/8})^{8/9}
       (N^{99/100}P^{1/2})^{1/9}\\
 &=N^{1/3+(8\eps-1/100)/9}P^{11/18}.
\end{align*}
Taking $\eps=1/1600$ makes the exponent of $N$ equal to
$1/3-1/1800$. Thus
\begin{equation}\label{elim}
 L_N\lesssim (NP)^{1/2}+N^{1/3}P^{11/18}.
\end{equation}
The implicit constant is independent of $N$, $E$ and $F$.

The estimate \eqref{triv} shows that
\begin{equation}\label{trivialcombine}
 L_N\lesssim\min\{P,Na\}
 \le\min\{P,NP^{1/2}\}.
\end{equation}
Combining \eqref{elim} and \eqref{trivialcombine}, we obtain
\begin{align}
 L_N
 &\lesssim\min\Big\{
 \min\{P,NP^{1/2}\},
 N^{1/2}P^{1/2}+N^{1/3}P^{11/18}
 \Big\}\notag\\
 &\le
 \min\big\{P,N^{1/2}P^{1/2}\big\}
 +\min\big\{NP^{1/2},N^{1/3}P^{11/18}\big\}.
 \label{twominimum}
\end{align}

Dividing by $N^{2/5}P^{3/5}$, we obtain
\begin{align*}
 \frac{L_N}{N^{2/5}P^{3/5}}
 &\lesssim \min\{(P/N)^{2/5},(N/P)^{1/10}\}\\
 &\quad+\min\{(P/N^6)^{1/90},(N^6/P)^{1/10}\}\\
 &\le \rho(P/N)+\rho(P/N^6).
\end{align*}
Thus
\[
 L_N\lesssim N^{2/5}P^{3/5}
 \left[
   \rho\left(\frac PN\right)
   +\rho\left(\frac{P}{N^6}\right)
 \right].
\]
This proves \eqref{twoscale}.
\hfill$\square$

\medskip

The following summability properties of $W_N(P)$ will be used
in the proofs of Theorems~\ref{frac} and~\ref{finite}.

\begin{lemma}\label{geolemma}
For every $\gamma>0$,
\begin{equation}\label{geo}
 \sup_{P>0}\sum_{N\in\dy}W_N(P)^\gamma
 \lesssim_\gamma1,
 \qquad
 \sup_{N\ge1}\sum_{j\ge0}W_N(2^j)^\gamma
 \lesssim_\gamma1.
\end{equation}
\end{lemma}

\begin{proof}
For $s>0$, $\rho(s)=\min\{s,s^{-1}\}^{1/90}=2^{-|\log_2 s|/90}$.
Consequently,
\begin{align}
 W_N(P)
 &=\rho\left(\frac PN\right)
   +\rho\left(\frac{P}{N^6}\right)\notag\\
 &=2^{-\frac1{90}|\log_2P-\log_2N|}
   +2^{-\frac1{90}|\log_2P-6\log_2N|}.
 \label{weightlog}
\end{align}
Using $(x+y)^\gamma\le2^{\max\{\gamma-1,0\}}(x^\gamma+y^\gamma)$
for $x,y\ge0$, we obtain
\begin{equation}\label{weightpower}
 W_N(P)^\gamma\le 2^{\max\{\gamma-1,0\}}
 \sum_{k\in\{1,6\}}2^{-\frac{\gamma}{90}|\log_2P-k\log_2N|}.
\end{equation}
For $\sigma>0$, $x\in\R$ and any integer $k\ge1$, enlarge
$\{kj:j\ge0\}$ to $\Z$ and split the sum at $\lfloor x\rfloor$.
Each half is bounded by $\sum_{j\ge0}2^{-\sigma j}$. Hence
\begin{equation}\label{uniformgeo}
 \sum_{j=0}^{\infty}2^{-\sigma|x-kj|}
 \le\frac{2}{1-2^{-\sigma}}.
\end{equation}
Substituting $N=2^j$ in \eqref{weightpower} and applying
\eqref{uniformgeo} with $\sigma=\gamma/90$ and $k=1,6$ gives
\begin{equation}\label{summationN}
 \sup_{P>0}\sum_{N\in\dy}W_N(P)^\gamma
 \le\frac{4\cdot2^{\max\{\gamma-1,0\}}}
          {1-2^{-\gamma/90}}
 <\infty.
\end{equation}
For fixed $N$, substitute $P=2^j$ and apply \eqref{uniformgeo}
with $k=1$ and $x=\log_2N,6\log_2N$. This gives
\begin{equation}\label{summationP}
 \sup_{N\ge1}\sum_{j=0}^{\infty}W_N(2^j)^\gamma
 \le\frac{4\cdot2^{\max\{\gamma-1,0\}}}
          {1-2^{-\gamma/90}}
 <\infty.
\end{equation}
Combining \eqref{summationN} and \eqref{summationP}
proves \eqref{geo}.
\end{proof}

\section{Fractional integration}\label{sum}
\subsection{Necessary conditions}
Set $t=1-\lambda$. We adapt the tests in \cite[Appendix 5.1]{Ki}.
Since $J_\lambda\delta_0(\pm m^3)=m^{-\lambda}$ for $m\ge1$ and
$J_\lambda\delta_0$ vanishes elsewhere,
\[
 \|J_\lambda\delta_0\|_{\ell^{q,\infty}}
  =\sup_{m\ge1}(2m)^{1/q}m^{-\lambda},\qquad
 \|J_\lambda\delta_0\|_{\ell^q}^q
  =2\sum_{m\ge1}m^{-\lambda q}\quad(q<\infty).
\]
Thus restricted weak type requires $1/q\le\lambda$, and strong
type requires $1/q<\lambda$. For $q=\infty$ the supremum norm is $1$.
Taking $E=\{-m^3:1\le m\le N\}$, restricted weak type gives
\[
 N^t\le J_\lambda\E(0)\le \|J_\lambda\E\|_{q,\infty}\lesssim N^{1/p},
\]
so $1/p\ge t$. For $1/p=t$ let $f_N(-m^3)=m^{-1/p}$ for $1\le m\le N$
and set $f_N=0$ elsewhere. Since $\lambda=1/p'$,
\[
 \frac{J_\lambda f_N(0)}{\|f_N\|_p}
 =\left(\sum_{m=1}^N\frac1m\right)^{1/p'}\longrightarrow\infty .
\]
Thus weak type requires $1/p>t$. Finally, if
$E=[1,2N^3]\cap\Z$, then $J_\lambda\E(n)\ge N^t$ for
$N^3<n\le2N^3$. Restricted weak type implies
\[
 N^{t+3/q}\le\|J_\lambda\E\|_{\ell^{q,\infty}}
 \lesssim (2N^3)^{1/p},
\]
which forces \eqref{main}.

\subsection{Summation for fixed sets}\label{fixedsets}
In this subsection, $E,F\subset\Z$ are nonempty finite
sets and $0<t<1$. For $1<q\le\infty$ and $g\ge0$ we use the weak norm
characterization in \cite{Gr},
\begin{equation}\label{settest}
 \|g\|_{\ell^{q,\infty}(\Z)}
 \approx_q
 \sup_{\substack{F\subset\Z\\0<|F|<\infty}}
 |F|^{-1/q'}\sum_{n\in F}g(n).
\end{equation}
Indeed, the supremum dominates the weak norm by testing finite
subsets of $\{g>\alpha\}$. Conversely, for $1<q<\infty$,
\[
 \sum_{n\in F}g(n)\le\|g\|_{q,\infty}\sum_{k=1}^{|F|} k^{-1/q}
 \le q'|F|^{1/q'}\|g\|_{q,\infty}.
\]
For $q=\infty$, use singletons. Thus restricted weak type $(p,q)$
is equivalent to
\begin{equation}\label{rw}
 \pair{J_\lambda\E}{\F}
 \lesssim_{p,q,\lambda}|E|^{1/p}|F|^{1/q'}.
\end{equation}
Recall that
\[
 I_{3,\lambda}f(n)
 =\sum_{m=1}^{\infty}m^{-\lambda}f(n-m^3),
 \qquad
 S_Nf(n)=\sum_{m=1}^{\infty}w(m/N)f(n-m^3).
\]
For every nonnegative finitely supported function $f$, we have
\begin{align}
 I_{3,\lambda}f(n)
 &=\sum_{N\in\dy}\sum_{N\le m<2N}
       m^{-\lambda}f(n-m^3)\notag\\
  &\le\sum_{N\in\dy}N^{t-1}
       \sum_{N\le m<2N}w(m/N)f(n-m^3)\notag\\
 &\le\sum_{N\in\dy}N^{t-1}S_Nf(n).
 \label{positive}
\end{align}
In particular,
\begin{align}
 \pair{I_{3,\lambda}\E}{\F}\le\sum_{n\in F}\sum_{N\in\dy}
           N^{t-1}S_N\E(n)=\sum_{N\in\dy}N^{t-1}L_N(E,F).
 \label{positivepair}
\end{align}

For the sum over negative $m$, reflection as in \eqref{reflect} gives
\begin{align*}
 \sum_{m=-\infty}^{-1}
       \frac{f(n-m^3)}{|m|^\lambda}
 =\sum_{m=1}^{\infty}
       \frac{Rf(-n-m^3)}{m^\lambda}=RI_{3,\lambda}Rf(n).
\end{align*}
Since $R^*=R$ and $R\E=\ind_{-E}$,
\begin{align*}
 \pair{RI_{3,\lambda}R\E}{\F}\le\sum_{N\in\dy}N^{t-1}L_N(-E,-F).
\end{align*}
Combining this with \eqref{reflect} and \eqref{positivepair},
we obtain
\begin{equation}\label{dyadicpair}
 \pair{J_\lambda\E}{\F}
 \le\sum_{N\in\dy}N^{t-1}
       \big(L_N(E,F)+L_N(-E,-F)\big).
\end{equation}
Since $|-E|=|E|$ and $|-F|=|F|$, it suffices to bound
$\sum_{N\in\dy}N^{t-1}L_N(E,F)$ in terms of $a,b$ alone.

Set $d=(1-5t/3)_+$, where $u_+=\max(u,0)$.
We claim that
\begin{equation}\label{set}
 \pair{J_\lambda\E}{\F}
 \lesssim_t P^t a^d.
\end{equation}
\smallskip
\noindent
\emph{Case 1. $0<t\le3/5$.}
By \eqref{triv} and Proposition~\ref{two}, we have
\begin{align}
 N^{t-1}L_N
 &\lesssim N^{t-1}
   \min\left\{Na,N^{2/5}P^{3/5}W_N(P)\right\}
   \notag\\
 &\le N^{t-3\theta/5}
   a^{1-\theta}P^{3\theta/5}W_N(P)^\theta
 \label{fixedinterpolation1}
\end{align}
for $0\leq\theta\leq1$.

Taking $\theta=5t/3\in(0,1]$ in \eqref{fixedinterpolation1} gives
\begin{align}
 N^{t-1}L_N
 &\lesssim
 a^dP^tW_N(P)^{5t/3}.
 \label{fixedcase1}
\end{align}

Since $5t/3>0$, Lemma~\ref{geolemma} gives
\begin{align}
 \sum_{N\in\dy}N^{t-1}L_N
 &\lesssim
 a^dP^t\sum_{N\in\dy}W_N(P)^{5t/3}
 \notag\\
 &\lesssim_t a^{1-2t/3}b^t.
 \label{fixedsum1}
\end{align}

\smallskip
\noindent
\emph{Case 2. $3/5\le t<1$.}
By \eqref{triv} and Proposition~\ref{two}, we have
\begin{align}
 N^{t-1}L_N
 &\lesssim N^{t-1}
    \min\left\{P,N^{2/5}P^{3/5}W_N(P)\right\}
    \notag\\
 &\le N^{t-1+2\theta/5}
   P^{1-2\theta/5}W_N(P)^\theta.
 \label{fixedinterpolation2}
\end{align}
Taking $\theta=5(1-t)/2\in(0,1]$ in \eqref{fixedinterpolation2} gives
\begin{align}
 N^{t-1}L_N
 \lesssim
 P^tW_N(P)^{5(1-t)/2}.
 \label{fixedcase2}
\end{align}

Since $5(1-t)/2>0$, Lemma~\ref{geolemma} gives
\begin{align}
 \sum_{N\in\dy}N^{t-1}L_N
 &\lesssim
 P^t\sum_{N\in\dy}W_N(P)^{5(1-t)/2}
 \notag\\
 &\lesssim_t P^t
 =a^dP^t,
 \label{fixedsum2}
\end{align}
where $d=0$.

At $t=3/5$, both choices give $\theta=1$ and $d=0$, so
\begin{align*}
 \sum_{N\in\dy}N^{-2/5}L_N
 \lesssim P^{3/5}\sum_{N\in\dy}W_N(P)\lesssim P^{3/5}.
\end{align*}
Thus there is no logarithmic loss at $t=3/5$.

Combining \eqref{fixedsum1} and \eqref{fixedsum2},
we obtain
\[
 \sum_{N\in\dy}N^{t-1}L_N(E,F)
 \lesssim_t
 (ab)^t a^{(1-5t/3)_+}
 =P^ta^d.
\]
Applying the same estimate to $-E$ and $-F$ gives
\[
 \sum_{N\in\dy}N^{t-1}L_N(-E,-F)
 \lesssim_t P^ta^d.
\]
Therefore, by \eqref{dyadicpair},
\begin{align*}
 \pair{J_\lambda\E}{\F}
 &\le\sum_{N\in\dy}N^{t-1}
        \big(L_N(E,F)+L_N(-E,-F)\big)\\
 &\lesssim_t P^ta^d.
\end{align*}
This proves \eqref{set}.

Assume the restricted weak type conditions in Theorem~\ref{frac},
\begin{equation}\label{restrictedconditions}
 \frac1p-\frac1q\ge\frac{1-\lambda}{3},
 \qquad
 \frac1p\ge1-\lambda,\qquad
\frac1q\le\lambda.
\end{equation}
Since $t=1-\lambda$, these conditions imply $1/p,1/q'\ge t$ and
\[
 1/p+1/q'\ge\max\{2t,1+t/3\}=2t+d.
\]
Consequently
\[
 |E|^{1/p}|F|^{1/q'}=P^t |E|^{1/p-t}|F|^{1/q'-t}
 \ge P^t a^{1/p+1/q'-2t}\ge P^t a^d.
\]
Combining this inequality with \eqref{set}, we obtain
\begin{align*}
 \pair{J_\lambda\E}{\F}
 \lesssim_t P^ta^d\le |E|^{1/p}|F|^{1/q'}.
\end{align*}
This proves \eqref{rw}.

Finally, by \eqref{settest},
\begin{align*}
 \|J_\lambda\E\|_{\ell^{q,\infty}(\Z)}
 &\approx_q\sup_{\substack{F\subset\Z\\0<|F|<\infty}}
 |F|^{-1/q'}\pair{J_\lambda\E}{\F}\\
 &\lesssim_{q,t}|E|^{1/p}=\|\E\|_{\ell^p(\Z)}.
\end{align*}
Thus we have proved
\[
\|J_\lambda\ind_E\|_{\ell^{q,\infty}(\Z)}
 \lesssim_{p,q,\lambda}|E|^{1/p}
\]
whenever
\[
 \frac1p-\frac1q\ge\frac{1-\lambda}{3},
 \qquad
 \frac1p\ge1-\lambda,\qquad
 \frac1q\le\lambda.
\]
This proves the restricted weak type assertion of Theorem~\ref{frac}.
\hfill$\square$
\subsection{From sets to functions}
Let $1\le p<\infty$, $1<q\le\infty$, and let $f,g$ be
nonnegative finitely supported sequences on $\Z$.

Let $f^*$ and $g^*$ denote the decreasing rearrangements of $f$
and $g$, respectively, given by
\begin{align*}
 f^*(k)
 &=\inf\left\{\alpha\ge0:
       \#\{n\in\Z:f(n)>\alpha\}<k\right\},\\
 g^*(k)
 &=\inf\left\{\alpha\ge0:
       \#\{n\in\Z:g(n)>\alpha\}<k\right\},
 \qquad k\in\NN.
\end{align*}
Choose bijections $\pi_f,\pi_g:\NN\to\Z$ such that
\[
 f(\pi_f(k))=f^*(k),\qquad
 g(\pi_g(k))=g^*(k),\qquad k\in\NN.
\]
For $i,j\ge0$, define
\begin{align*}
 E_i=\{\pi_f(k):2^i\le k<2^{i+1}\},\qquad
 F_j=\{\pi_g(k):2^j\le k<2^{j+1}\}.
\end{align*}
Then
\begin{align}
 f(n)=\sum_{i\ge0}f(n)\ind_{E_i}(n)\le\sum_{i\ge0}f^*(2^i)\ind_{E_i}(n)=\sum_{i\ge0}2^{-i/p}u_i\ind_{E_i}(n),
 \label{rankdecompositionf}
\end{align}
where $u_i=2^{i/p}f^*(2^i)$. Similarly,
\[g(n)\le\sum_{j\ge0}2^{-j/q'}v_j\ind_{F_j}(n)\]
with $v_j=2^{j/q'}g^*(2^j)$.

Using the monotonicity of $f^*$, we have
\begin{equation}\label{rankcoefficientf}
 u_i^p
 =2^if^*(2^i)^p
 \le2\sum_{k=2^{i-1}+1}^{2^i}f^*(k)^p,
 \qquad i\ge1.
\end{equation}
Consequently,
\begin{align}
 \|u\|_{\ell^p}^p
 \le f^*(1)^p
   +2\sum_{i=1}^{\infty}
       \sum_{k=2^{i-1}+1}^{2^i}f^*(k)^p
   \le2\|f\|_{\ell^p}^p.
 \label{ranknormf}
\end{align}

Similarly,
\[
 \|v\|_{\ell^{q'}}\le2^{1/q'}\|g\|_{\ell^{q'}}.
\]

Let $T$ be a positive linear operator. Then
\begin{align}
 \pair{Tf}{g}
 &=\sum_{n\in\Z}Tf(n)g(n)\notag\\
 &\le\sum_{n\in\Z}
   \left(\sum_{i\ge0}
       2^{-i/p}u_iT\ind_{E_i}(n)\right)
   \left(\sum_{j\ge0}
       2^{-j/q'}v_j\ind_{F_j}(n)\right)
   \notag\\
 &=\sum_{i,j\ge0}2^{-i/p-j/q'}u_iv_j
       \pair{T\ind_{E_i}}{\ind_{F_j}}.
 \label{rankpair}
\end{align}
Since $|E_i|=2^i$ and $|F_j|=2^j$,
\begin{equation}\label{normalizedrankpair}
 \pair{Tf}{g}
 \le\sum_{i,j\ge0}u_iv_j
 \frac{\pair{T\ind_{E_i}}{\ind_{F_j}}}
      {|E_i|^{1/p}|F_j|^{1/q'}}.
\end{equation}
Applying \eqref{set} and taking $T=J_\lambda$, we obtain
\begin{align*}
 \pair{J_\lambda\ind_{E_i}}{\ind_{F_j}}
 &\lesssim_t
 (|E_i||F_j|)^t
 \min\{|E_i|,|F_j|\}^{d}\\
 &=2^{t(i+j)+d\min\{i,j\}},
\end{align*}
where $t=1-\lambda$ and $d=(1-5t/3)_+$.

Consequently,
\begin{align}
 \frac{\pair{J_\lambda\ind_{E_i}}{\ind_{F_j}}}
       {|E_i|^{1/p}|F_j|^{1/q'}}\lesssim_t
 2^{-\left(\frac1p-t\right)i
    -\left(\frac1{q'}-t\right)j
    +d\min\{i,j\}}.
 \label{normalizedsetestimate}
\end{align}
Substituting \eqref{normalizedsetestimate}
into \eqref{normalizedrankpair}, we conclude that
\begin{equation}\label{rankdec}
 \pair{J_\lambda f}{g}
 \lesssim_t
 \sum_{i,j\ge0}u_iv_j
 2^{-\left(\frac1p-t\right)i
    -\left(\frac1{q'}-t\right)j
    +d\min\{i,j\}}.
\end{equation}

\subsection{Strong type on and off the scaling line}
Assume \eqref{main} and $1/p,1/q'>t$. In particular,
$p<q$, $p<\infty$ and $q'<\infty$. Let $f,g$ be nonnegative
finitely supported sequences on $\Z$.
We shall prove that
\begin{equation}\label{strongbilinear}
 \pair{J_\lambda f}{g}
 \lesssim_{p,q,\lambda}
 \|f\|_{\ell^p}\|g\|_{\ell^{q'}}.
\end{equation}
Thus, by \eqref{rankdec}, it suffices to show that
\begin{align}
 \sum_{i,j\ge0}u_iv_j
   2^{-\left(\frac1p-t\right)i
      -\left(\frac1{q'}-t\right)j
      +d\min\{i,j\}}\lesssim_{p,q,t}
 \|u\|_{\ell^p}\|v\|_{\ell^{q'}}.
 \label{discretebilinear}
\end{align}
By \eqref{main} and the strict side conditions,
\[
 (1/p-t)+(1/q'-t)\ge\max\{0,1-5t/3\}=d .
\]
Subtracting the contribution of $\min\{i,j\}$ gives
\begin{align*}
 &-(1/p-t)i-(1/q'-t)j+d\min\{i,j\}\le
 \begin{cases}
 -(1/q'-t)(j-i),& i\le j,\\
 -(1/p-t)(i-j),& j<i .
 \end{cases}
\end{align*}
In particular, setting
\[
 \delta
 =\min\left\{\frac1p-t,\frac1{q'}-t\right\}
 =\min\left\{
     \frac1p-(1-\lambda),
     \lambda-\frac1q
   \right\}>0,
\]
we obtain
\begin{equation}\label{geometricdecay}
 2^{-\left(\frac1p-t\right)i
    -\left(\frac1{q'}-t\right)j
    +d\min\{i,j\}}
 \le2^{-\delta|i-j|}.
\end{equation}

For convenience, set
\[
 u_i=v_i=0,\qquad i<0.
\]
For each $h\in\Z$, H\"older's inequality and
$\ell^{q'}\subseteq\ell^{p'}$ give
\[
 \sum_{i\in\Z}u_i v_{i+h}
 \le\|u\|_{\ell^p}\|v\|_{\ell^{p'}}
 \le\|u\|_{\ell^p}\|v\|_{\ell^{q'}}.
\]
Summing first over $j-i=h$ in \eqref{rankdec}, we obtain
\begin{align}
 \pair{J_\lambda f}{g}
 &\lesssim_t\sum_{h\in\Z}2^{-\delta|h|}
              \sum_{i\in\Z}u_i v_{i+h}\notag\\
 &\le \frac{1+2^{-\delta}}{1-2^{-\delta}}
          \|u\|_{\ell^p}\|v\|_{\ell^{q'}}\notag\\
 &\lesssim_{p,q,\lambda}\|f\|_{\ell^p}\|g\|_{\ell^{q'}}.
 \label{strongpairing}
\end{align}
This proves \eqref{strongbilinear}.

For $f\ge0$ of finite support, take the supremum in
\eqref{strongbilinear} over nonnegative finitely supported $g$
with $\|g\|_{q'}\le1$. For general $f\in\ell^p$, apply the bound to
$|f|\ind_{[-M,M]}$ and use
$J_\lambda(|f|\ind_{[-M,M]})\uparrow J_\lambda|f|$.
The limit is finite at each site, so the defining series converges
absolutely and $|J_\lambda f|\le J_\lambda|f|$. Thus
\[
 \|J_\lambda f\|_{\ell^q(\Z)}
 \lesssim_{p,q,\lambda}
 \|f\|_{\ell^p(\Z)}
\]
whenever
\[
 \frac1p-\frac1q\ge\frac{1-\lambda}{3},
 \qquad
 \frac1p>1-\lambda,\qquad
 \frac1q<\lambda.
\]
This completes the strong type estimates in
Theorem~\ref{frac}.
\hfill$\square$
\subsection{Weak type on the output boundary}

It remains to consider the case
\begin{equation}\label{weakconditions}
 \frac1p-\frac1q\ge\frac{1-\lambda}{3},
 \qquad
 \frac1p>1-\lambda,\qquad
 \frac1q=\lambda.
\end{equation}
These conditions imply $1/q'=t$ and
\[
 1/p\ge\max\{t,1-2t/3\}=t+d .
\]
We first take $f\ge0$ of finite support.
By \eqref{settest}, it suffices to prove
\begin{equation}\label{weaktest}
 \pair{J_\lambda f}{\F}
 \lesssim_{p,t}\|f\|_{\ell^p}|F|^t
\end{equation}
uniformly in all nonempty finite sets $F\subset\Z$.

\emph{The case $1/p>t+d$.}
Using \eqref{set} and $d\ge0$, we obtain
\begin{align}
 \pair{J_\lambda f}{\F}
 &\le\sum_{i\ge0}2^{-i/p}u_i
       \pair{J_\lambda\ind_{E_i}}{\F}
       \notag\\
 &\lesssim_t
 |F|^t\sum_{i\ge0}
       u_i2^{-i(1/p-t-d)}
      \lesssim_{p,t}|F|^t\|f\|_{\ell^p}.
 \label{weaknoncritical}
\end{align}
This proves \eqref{weaktest} whenever $1/p>t+d$.

\emph{The case $1/p=t+d$.} Since $1/p>t$, we have $d>0$,
so $0<t<3/5$. The remaining endpoint is
\begin{equation}\label{corner}
 \frac1p=1-\frac{2t}{3},\qquad
 \frac1{q'}=t.
\end{equation}
At this endpoint,
\[
 \sum_{i\ge0}2^{-i(1/p-t-d)}
 =\sum_{i\ge0}1
 =\infty.
\]
To recover summability, we retain the dependence on $N$ in
Proposition~\ref{two}.

\begin{lemma}\label{extra}
For $0<t<3/5$, there exists $\nu=\nu(t)>0$ such that
\begin{equation}\label{gain}
 \pair{J_\lambda\E}{\F}
 \lesssim_t
 a^{1-2t/3}b^t
 \left[
  a^{-\nu}+\left(\frac ab\right)^\nu
 \right].
\end{equation}
More precisely, one may take
\[
 \nu=\min\left\{
       \frac{t}{108},
       \frac{3/5-t}{14}
      \right\}.
\]
\end{lemma}

\begin{proof}
By \eqref{triv} and \eqref{twoscale},
\begin{equation}\label{gainminimum}
 L_N\lesssim
 \min\left\{
 Na,N^{2/5}P^{3/5}W_N(P)
 \right\}.
\end{equation}

Set $N_0=ba^{-2/3}=Pa^{-5/3}$. Since
$P^{3/5}=aN_0^{3/5}$ and $aN_0^t=a^{1-2t/3}b^t$,
\eqref{gainminimum} gives
\begin{equation}\label{normalizedgain}
 \frac{N^{t-1}L_N}{aN_0^t}
 \lesssim
 \min\left\{
 \left(\frac N{N_0}\right)^t,
 \left(\frac N{N_0}\right)^{t-3/5}W_N(P)
 \right\}.
\end{equation}

Use the first term of \eqref{normalizedgain} for $N\le N_0$ and
the second term with $W_N(P)\le2$ for $N>N_0$. This gives
\begin{align}
 \frac{N^{t-1}L_N}{aN_0^t}
 \lesssim
 2^{-\min\{t,3/5-t\}|\log_2(N/N_0)|}.
 \label{decayN0}
\end{align}
Since $0<5t/3<1$, the weighted geometric mean of the two terms
in \eqref{normalizedgain} also gives
\begin{align}
 \frac{N^{t-1}L_N}{aN_0^t}
 \lesssim
 \left[
 \left(\frac N{N_0}\right)^t
 \right]^{1-5t/3}
 \left[
 \left(\frac N{N_0}\right)^{t-3/5}
 W_N(P)
 \right]^{5t/3}
=W_N(P)^{5t/3}.
 \label{decayW}
\end{align}
Combining \eqref{decayN0} and \eqref{decayW},
\begin{align}
 \frac{N^{t-1}L_N}{aN_0^t}
 &\lesssim
 \min\left\{
 2^{-\min\{t,3/5-t\}|\log_2(N/N_0)|},
 W_N(P)^{5t/3}
 \right\}\notag\\
 &\le
 2^{-\frac12\min\{t,3/5-t\}|\log_2(N/N_0)|}
 W_N(P)^{5t/6}.
 \label{combineddecay}
\end{align}

On the other hand,
\begin{align*}
 W_N(P)
 =\rho\left(\frac PN\right)
   +\rho\left(\frac P{N^6}\right)=2^{-\frac1{90}|\log_2(P/N)|}
   +2^{-\frac1{90}|\log_2(P/N^6)|}.
\end{align*}
Since $
 0<\frac{5t}{6}<\frac12<1$,
\begin{align}
 W_N(P)^{5t/6}
 &\le
 2^{-\frac{5t}{6\cdot90}|\log_2(P/N)|}
 +2^{-\frac{5t}{6\cdot90}|\log_2(P/N^6)|}
 \notag\\
 &=\sum_{k\in\{1,6\}}
 2^{-\frac{t}{108}|\log_2(P/N^k)|}.
 \label{expandedweight}
\end{align}
Substituting \eqref{expandedweight} into
\eqref{combineddecay}, we obtain
\begin{align}
 \frac{N^{t-1}L_N}{aN_0^t}
 \lesssim_t
 \sum_{k\in\{1,6\}}
 2^{-\frac12\min\{t,3/5-t\}|\log_2(N/N_0)|}
 2^{-\frac{t}{108}|\log_2(P/N^k)|}.
 \label{doubledecay}
\end{align}
Choose
\begin{equation}\label{choiceofnu}
 \nu=\min\left\{
 \frac{t}{108},\frac{3/5-t}{14}
 \right\}>0.
\end{equation}
It follows that
\begin{equation}\label{nuexponents}
 \frac12\min\{t,3/5-t\}\ge7\nu.
\end{equation}

For $k\in\{1,6\}$, use
$\log_2(P/N_0^k)=\log_2(P/N^k)+k\log_2(N/N_0)$.
By \eqref{choiceofnu}, \eqref{nuexponents} and $k+1\le7$, the triangle inequality gives
\begin{align*}
 \frac12\min\{t,3/5-t\}
   \left|\log_2\frac N{N_0}\right|
 +\frac{t}{108}
   \left|\log_2\frac P{N^k}\right|
 &\ge
 7\nu\left|\log_2\frac N{N_0}\right|
 +\nu\left|\log_2\frac P{N^k}\right|\\
 &\ge
 \nu\left|\log_2\frac N{N_0}\right|
 +\nu\left|\log_2\frac P{N_0^k}\right|.
\end{align*}

Therefore, \eqref{doubledecay} yields
\begin{equation}\label{transferreddecay}
 \frac{N^{t-1}L_N}{aN_0^t}
 \lesssim_t
 2^{-\nu|\log_2(N/N_0)|}
 \sum_{k\in\{1,6\}}
 2^{-\nu|\log_2(P/N_0^k)|}.
\end{equation}

Since $P/N_0=a^{5/3}$ and $P/N_0^6=(a/b)^5$, summing
\eqref{transferreddecay} by \eqref{uniformgeo} yields
\begin{align*}
 \sum_{N\in\dy}\frac{N^{t-1}L_N}{aN_0^t}
 &\lesssim_t
 \left(\sum_{N\in\dy}2^{-\nu|\log_2(N/N_0)|}\right)
 \sum_{k\in\{1,6\}}2^{-\nu|\log_2(P/N_0^k)|}\\
 &\lesssim_t 2^{-\nu|\log_2(P/N_0)|}
           +2^{-\nu|\log_2(P/N_0^6)|}\\
 &=a^{-5\nu/3}+(a/b)^{5\nu}\\
 &\le a^{-\nu}+(a/b)^\nu .
\end{align*}
Multiplying by $aN_0^t=a^{1-2t/3}b^t$ now gives
\[
 \sum_{N\in\dy}N^{t-1}L_N(E,F)
 \lesssim_t a^{1-2t/3}b^t\big(a^{-\nu}+(a/b)^\nu\big).
\]
The same estimate holds for $(-E,-F)$. By \eqref{dyadicpair},
\begin{align*}
 \pair{J_\lambda\E}{\F}
 &\lesssim_t
 a^{1-2t/3}b^t
 \left[
 a^{-\nu}+\left(\frac ab\right)^\nu
 \right].
\end{align*}
This proves \eqref{gain}.
\end{proof}
At \eqref{corner}, $1/p=t+d=1-2t/3$. Lemma~\ref{extra}
for $2^i\le|F|$ and \eqref{set} for $2^i>|F|$ give
\[
 \frac{\pair{J_\lambda\ind_{E_i}}{\F}}{2^{i/p}|F|^t}
 \lesssim_t
 \begin{cases}
  2^{-\nu i}+(2^i/|F|)^\nu,&2^i\le|F|,\\
  (|F|/2^i)^d,&2^i>|F|.
 \end{cases}
\]
The sum of the three geometric series is at most
$2/(1-2^{-\nu})+1/(1-2^{-d})$. Hence
\begin{align}
 \sum_{i\ge0}
 \frac{\pair{J_\lambda\ind_{E_i}}{\F}}
      {2^{i/p}|F|^t}
 \lesssim_t
 \sum_{2^i\le|F|}
 \left[
 2^{-\nu i}
 +\left(\frac{2^i}{|F|}\right)^\nu
 \right]
 +\sum_{2^i>|F|}
 \left(\frac{|F|}{2^i}\right)^d
 \lesssim_t1.
 \label{weakuniformsum}
\end{align}
By \eqref{rankdecompositionf}, \eqref{settest} and \eqref{weakuniformsum},
\begin{align*}
 \|J_\lambda f\|_{\ell^{q,\infty}}
 &\approx_q\sup_{0<|F|<\infty}|F|^{-t}\pair{J_\lambda f}{\F}\notag\\
 &\le\sup_{0<|F|<\infty}\sum_{i\ge0}u_i
       \frac{\pair{J_\lambda\ind_{E_i}}{\F}}{2^{i/p}|F|^t}
 \lesssim_t\|u\|_{\ell^\infty}\le\|f\|_{\ell^p}.
\end{align*}
For $f\in\ell^p(\Z)$, set
\[
 f_M(n)=|f(n)|\ind_{[-M,M]}(n).
\]
For every finite set $F\subset\Z$, monotone convergence gives
\begin{align*}
 \pair{J_\lambda|f|}{\F}
 &=\sum_{n\in F}J_\lambda|f|(n)=\lim_{M\to\infty}
   \sum_{n\in F}J_\lambda f_M(n)\\
 &=\lim_{M\to\infty}
   \pair{J_\lambda f_M}{\F}\lesssim_{p,t}
 |F|^t\lim_{M\to\infty}\|f_M\|_{\ell^p}\\
 &=|F|^t\|f\|_{\ell^p}.
\end{align*}
Consequently,
\begin{align*}
 \|J_\lambda f\|_{\ell^{q,\infty}}
 &\le\|J_\lambda|f|\|_{\ell^{q,\infty}}\approx_q
 \sup_{\substack{F\subset\Z\\0<|F|<\infty}}
 |F|^{-t}\pair{J_\lambda|f|}{\F}\lesssim_{p,q,\lambda}\|f\|_{\ell^p}.
\end{align*}
Therefore, we have
\[
 \|J_\lambda f\|_{\ell^{q,\infty}(\Z)}
 \lesssim_{p,q,\lambda}\|f\|_{\ell^p(\Z)}
\]
whenever
\[
\frac1p-\frac1q\ge\frac{1-\lambda}{3},
 \qquad
 \frac1p>1-\lambda,\qquad
 \frac1q\le\lambda.
\]
For $1/q<\lambda$, weak type follows from the strong bound and
$\ell^q\subseteq\ell^{q,\infty}$. This completes the proof of
Theorem~\ref{frac}.
\section{Sharp finite averages}\label{avsec}

In this section, we prove Theorem~\ref{finite}.
Recall that
\[
 A_Nf(n)=\frac1N\sum_{m=1}^{N}f(n-m^3),
 \qquad N\in\NN.
\]
We shall establish
\[
 \|A_N\|_{\ell^p(\Z)\to\ell^q(\Z)}
 \approx_{p,q}
 N^{-\min\{3(1/p-1/q),\,1/p,\,1/q'\}},
 \qquad 1\le p\le q\le\infty.
\]

The main step is to establish the endpoint estimate
\begin{equation}\label{centralendpoint}
 \|A_Nf\|_{\ell^{5/2}(\Z)}
 \lesssim N^{-3/5}\|f\|_{\ell^{5/3}(\Z)}.
\end{equation}
Interpolation with the estimates at $(1,1)$, $(\infty,\infty)$
and $(1,\infty)$ gives the remaining upper bounds.

\subsection{The central estimate}
Recall that
\[
 S_Nf(n)=\sum_{m\ge1}w(m/N)f(n-m^3).
\]
We first prove that
\begin{equation}\label{smoothcentral}
 \|S_Nf\|_{\ell^{5/2}}
 \lesssim N^{2/5}\|f\|_{\ell^{5/3}}.
\end{equation}

Let $f,g$ be nonnegative finitely supported sequences on $\Z$.
Take $p=q'=5/3$ and $p'=q=5/2$ in \eqref{rankpair}.

Since $|E_i||F_j|=2^{i+j}$, Proposition~\ref{two} gives
\begin{align}
 \pair{S_Nf}{g}
 &\le\sum_{i,j\ge0}2^{-3(i+j)/5}u_iv_j
       \pair{S_N\ind_{E_i}}{\ind_{F_j}}\notag\\
 &\lesssim N^{2/5}\sum_{i,j\ge0}u_iv_j W_N(2^{i+j})\notag\\
 &= N^{2/5}\sum_{k\ge0}W_N(2^k)\sum_{i=0}^k u_i v_{k-i}.
 \label{centralbilinear}
\end{align}
By H\"older's inequality and $\ell^{5/3}\subseteq\ell^{5/2}$,
\[
 \sum_{i=0}^k u_i v_{k-i}
 \le\|u\|_{\ell^{5/3}}\|v\|_{\ell^{5/2}}
 \le\|u\|_{\ell^{5/3}}\|v\|_{\ell^{5/3}}
 \lesssim\|f\|_{\ell^{5/3}}\|g\|_{\ell^{5/3}}.
\]
Using \eqref{geo} with $\gamma=1$ in \eqref{centralbilinear} gives
\begin{align}
 \pair{S_Nf}{g}
 &\lesssim N^{2/5}
 \left(\sum_{k=0}^{\infty}W_N(2^k)\right)
 \left(\sup_{k\ge0}\sum_{i=0}^{k}u_iv_{k-i}\right)
 \notag\\
 &\lesssim N^{2/5}
 \|f\|_{\ell^{5/3}}\|g\|_{\ell^{5/3}}.
 \label{centralpairing}
\end{align}

By positivity of $S_N$, for arbitrary complex-valued finitely supported
sequences $f,g$, we have
\begin{align*}
 |\pair{S_Nf}{g}|
 \le\pair{S_N|f|}{|g|}\lesssim N^{2/5}
 \|f\|_{\ell^{5/3}}\|g\|_{\ell^{5/3}}.
\end{align*}
By duality and density, we have
\begin{equation}\label{smoothaverage}
 \|S_N\|_{\ell^{5/3}\to\ell^{5/2}}\lesssim N^{2/5}.
\end{equation}
For every $N\in\NN$,
\[
 \{1,\ldots,N\}
 =
 \bigcup_{\substack{M\in\dy\\M\le N}}
 \big\{m\in\NN:M\le m<2M,\ m\le N\big\}.
\]
Hence,
\begin{align}
 |A_Nf(n)|
 &\le\frac1N\sum_{m=1}^{N}|f(n-m^3)|
 =\frac1N
 \sum_{\substack{M\in\dy\\M\le N}}
 \sum_{\substack{M\le m<2M\\m\le N}}
 |f(n-m^3)|\notag\\
 &\le\frac1N
 \sum_{\substack{M\in\dy\\M\le N}}
 \sum_{m\ge1}w(m/M)|f(n-m^3)|
 \notag\\
 &=\frac1N
 \sum_{\substack{M\in\dy\\M\le N}}S_M|f|(n).
 \label{sharpcutoff}
\end{align}

Applying Minkowski's inequality and \eqref{smoothaverage},
we have
\begin{align*}
 \|A_Nf\|_{\ell^{5/2}}
 &\le\frac1N
 \left\|
 \sum_{\substack{M\in\dy\\M\le N}}S_M|f|
 \right\|_{\ell^{5/2}}\le\frac1N
 \sum_{\substack{M\in\dy\\M\le N}}
 \|S_M|f|\|_{\ell^{5/2}}\\
 &\lesssim\frac1N
 \sum_{\substack{M\in\dy\\M\le N}}
 M^{2/5}\|f\|_{\ell^{5/3}}=\frac1N
 \sum_{j=0}^{\lfloor\log_2N\rfloor}
 2^{2j/5}\|f\|_{\ell^{5/3}}\\
 &\lesssim N^{-3/5}\|f\|_{\ell^{5/3}}.
\end{align*}
This proves \eqref{centralendpoint}.

\subsection{Interpolation and sharpness}
\subsubsection{The upper bound}
By the triangle inequality and translation invariance, we have
\begin{equation}\label{elementaryvertices}
 \|A_N\|_{1\to1}\le1,\qquad
 \|A_N\|_{\infty\to\infty}\le1,\qquad
 \|A_N\|_{1\to\infty}\le N^{-1}.
\end{equation}
For the test functions $\delta_0$ and $\ind_{\Z}$ we have
\[
 \|A_N\delta_0\|_{\ell^1}=1,\qquad
 \|A_N\delta_0\|_{\ell^\infty}=N^{-1},
 \qquad
 A_N\ind_{\Z}=\ind_{\Z}.
\]
Hence
\begin{equation}\label{exactvertices}
 \|A_N\|_{1\to1}=\|A_N\|_{\infty\to\infty}=1,\qquad
 \|A_N\|_{1\to\infty}=N^{-1}.
\end{equation}

For $1\le p\le q\le\infty$, set
\[
 \sigma=\min\left\{3(\frac1p-\frac1q),\frac1p,\frac1{q'}\right\}.
\]
In the $(1/p,1/q')$ plane use the points $(1,0)$, $(0,1)$,
$(1,1)$ and $(3/5,3/5)$, in that order. Define
\[
 \theta_1=\frac1p-\sigma,\qquad
 \theta_2=\frac1{q'}-\sigma,\qquad
 \theta_3=\frac{3(1/p-1/q)-\sigma}{2},\qquad
 \theta_4=\frac52\left(\sigma-\frac1p+\frac1q\right).
\]
Applying Riesz--Thorin interpolation to \eqref{centralendpoint}
and \eqref{exactvertices}
with these weights \cite{Gr} gives
\begin{align}
 \|A_N\|_{\ell^p\to\ell^q}
 &\le
 \|A_N\|_{\ell^1\to\ell^1}^{\theta_1}
 \|A_N\|_{\ell^\infty\to\ell^\infty}^{\theta_2}
 \|A_N\|_{\ell^1\to\ell^\infty}^{\theta_3}
 \|A_N\|_{\ell^{5/3}\to\ell^{5/2}}^{\theta_4}
 \notag\\
 &\lesssim
N^{-\theta_3-\frac35\theta_4}=N^{-\sigma}.
 \label{averageupper}
\end{align}
Consequently,
\begin{equation}\label{averageupperfinal}
 \|A_N\|_{\ell^p\to\ell^q}
 \lesssim
 N^{-\min\left\{
 3\left(\frac1p-\frac1q\right),
 \frac1p,\frac1{q'}
 \right\}}.
\end{equation}

\subsubsection{The lower bound}
For the point mass $f=\delta_0$ we have
\[
 A_N\delta_0(n)
 =\frac1N\sum_{m=1}^{N}\delta_0(n-m^3)
 =\frac1N\ind_{\{m^3:1\le m\le N\}}(n).
\]
There are exactly $N$ nonzero entries, each equal to $N^{-1}$.
Thus, for $1\le q\le\infty$,
\[
 \|A_N\delta_0\|_{\ell^q}=N^{1/q}N^{-1}=N^{-1/q'}.
\]
Hence
\begin{equation}\label{averagelower1}
 \|A_N\|_{\ell^p\to\ell^q}
 \ge
 \frac{\|A_N\delta_0\|_{\ell^q}}
      {\|\delta_0\|_{\ell^p}}
 =N^{-1/q'}.
\end{equation}
Next, let
\[
 f=\ind_{\{-m^3:1\le m\le N\}}.
\]
Since $A_Nf(0)=1$ and $\|f\|_{\ell^p}=N^{1/p}$,
\begin{align}
 \|A_N\|_{\ell^p\to\ell^q}
 \ge\frac{\|A_Nf\|_{\ell^q}}
           {\|f\|_{\ell^p}}\ge\frac{|A_Nf(0)|}{N^{1/p}}=N^{-1/p}.
 \label{averagelower2}
\end{align}
Finally, let
\[
 f=\ind_{[1,2N^3]\cap\Z}.
\]
For $N^3<n\le2N^3$ and $1\le m\le N$, we have
$1\le n-N^3\le n-m^3\le n-1<2N^3$.
Hence
\[
 f(n-m^3)=1
\]
and
\begin{align*}
 A_Nf(n)
 =\frac1N\sum_{m=1}^{N}f(n-m^3)=\frac1N\sum_{m=1}^{N}1=1.
\end{align*}
Thus
\[
 A_Nf(n)\ge\ind_{(N^3,2N^3]\cap\Z}(n).
\]
Consequently,
\begin{equation}\label{averagelower3}
 \|A_N\|_{\ell^p\to\ell^q}
 \ge\frac{\|A_Nf\|_{\ell^q}}{\|f\|_{\ell^p}}
 \ge\frac{N^{3/q}}{(2N^3)^{1/p}}
 =2^{-1/p}N^{-3(1/p-1/q)}.
\end{equation}
Combining \eqref{averagelower1}, \eqref{averagelower2}
and \eqref{averagelower3}, we obtain
\begin{align}
 \|A_N\|_{\ell^p\to\ell^q}
 &\ge\max\left\{
 N^{-1/q'},N^{-1/p},
 2^{-1/p}N^{-3(1/p-1/q)}
 \right\}\notag\\
 &\ge\frac12
 N^{-\min\left\{
 3(1/p-1/q),1/p,1/q'
 \right\}}.
 \label{averagelowerfinal}
\end{align}
Together with \eqref{averageupperfinal}, this yields
\[
 \|A_N\|_{\ell^p(\Z)\to\ell^q(\Z)}
 \approx
 N^{-\min\left\{
 3\left(\frac1p-\frac1q\right),
 \frac1p,\frac1{q'}
 \right\}},
 \qquad 1\le p\le q\le\infty.
\]
This completes the proof of Theorem~\ref{finite}.
\hfill$\square$
\begin{corollary}\label{conjugateaverage}
Let $1\le p\le2$. Then
\begin{equation}\label{conjugatenorm}
 \|A_N\|_{\ell^p\to\ell^{p'}}
 \approx
 \begin{cases}
 N^{-1/p},
 &1\le p\le\dfrac53,\\[5pt]
 N^{-3(2/p-1)},
 &\dfrac53\le p\le2.
 \end{cases}
\end{equation}
\end{corollary}

\begin{proof}
Taking $q=p'$ in Theorem~\ref{finite}, we have
\[
 \frac1q=1-\frac1p,\qquad
 \frac1{q'}=\frac1p,
\]
and hence
\begin{align*}
 \|A_N\|_{\ell^p\to\ell^{p'}}
 &\approx
 N^{-\min\left\{
 3\left(\frac2p-1\right),
 \frac1p
 \right\}}.
\end{align*}
This proves \eqref{conjugatenorm}.
\end{proof}

\end{document}